\documentclass[11pt,a4paper,twoside,reqno]{amsart}
\usepackage[utf8]{inputenc}
\usepackage[margin=0.9in]{geometry} 
\usepackage{amsthm}
\usepackage{amsmath}
\usepackage{amsfonts}
\usepackage{amssymb}
\usepackage{url}
\usepackage{hyperref}
\usepackage[makeroom]{cancel}
\usepackage{enumerate}
\usepackage{mathrsfs}
\usepackage{xcolor}
\usepackage{mathtools}
\mathtoolsset{showonlyrefs}

\newtheorem{thm}{Theorem}

\newtheorem{lem}{Lemma}[section]

\newtheorem*{rem*}{Remark}

\newcommand{\supp}{\operatorname{supp}}

\counterwithin{Theorem}{section}
\numberwithin{equation}{section}

\allowdisplaybreaks

\title{A complete disproof of the inhomogeneous Duffin--Schaeffer conjecture}
\author{Manuel Hauke-Treuer}
\begin{document}

\newcommand{\Addresses}{{
  \bigskip
  \footnotesize

  Manuel Hauke-Treuer, \textsc{Institute of Analysis and Number Theory, TU Graz},\par 
  \textit{E-mail address:} \texttt{hauke@math.tugraz.at}\vspace{5mm}
  }
  }

	\begin{abstract}
		The Koukoulopoulos--Maynard Theorem, formerly known as the Duffin--Schaeffer Conjecture, gives a zero-full dichotomy for the approximation of irrational numbers by reduced fractions for arbitrary approximation functions. 
        In this article, we disprove the inhomogeneous analogue of the Duffin--Schaeffer Conjecture, introduced by Ram\'{i}rez, in its strongest possible form: for every non-zero real inhomogeneous parameter, there exists an approximation function that violates the conjectured dichotomy. 
	\end{abstract}
	\maketitle
\section{Introduction and statement of results}

    The Khintchine--Szüsz Theorem \cite{K24,szusz}, a cornerstone of metric Diophantine approximation, gives a zero-full dichotomy for the set of (inhomogeneously) $\psi$-approximable numbers: writing 
	
	\[W(\psi,\gamma) := \left\{\alpha \in [0,1): \left\lvert \alpha - \frac{a + \gamma}{q}\right\rvert \leq \frac{\psi(q)}{q} \quad \text{for infinitely many } (a,q) \in \mathbb{Z} \times \mathbb{N}\right\},\]
	we have for every monotonically decreasing\footnote{Khintchine and Szüsz assumed the stronger condition that $q \mapsto q\psi(q)$ is decreasing; the weaker monotonicity assumption on $\psi$ is due to Schmidt \cite{S64}.} function $\psi: \mathbb{N} \to [0,\infty)$ and every $\gamma \in \mathbb{R}$ that
	
	\begin{equation}\label{khintchine}\lambda(W(\psi,\gamma)) = \begin{cases} 0 \quad &\text{ if } \sum_{q \in \mathbb{N}} \psi(q) < \infty, \\ 
		1 &\text{ if } \sum_{q \in \mathbb{N}} \psi(q) = \infty,
	\end{cases}\end{equation}
	where $\lambda$ denotes Lebesgue measure.\\
	
	Duffin and Schaeffer \cite{DS41} showed that in the homogeneous case $\gamma = 0$, the monotonicity assumption in the above statement is necessary. They proposed a modified  version involving only reduced fractions, which they conjectured to hold for arbitrary approximation functions. This was confirmed in a breakthrough by Koukoulopoulos and Maynard  \cite{KM}:
	writing  
	\[W'(\psi,\gamma) := \left\{\alpha \in [0,1): \left\lvert \alpha - \frac{a + \gamma}{q}\right\rvert \leq \frac{\psi(q)}{q} \quad \text{for infinitely many } (a,q) \in \mathbb{Z} \times \mathbb{N}, \gcd(a,q) = 1\right\},\]
	we have for arbitrary (not necessarily monotonic) $\psi: \mathbb{N} \to [0,\infty)$ and $\gamma = 0$ that
	\begin{equation}\label{eq:IDSC}\lambda(W'(\psi,\gamma)) = \begin{cases} 0 \quad&\text{ if } \sum_{q \in \mathbb{N}} \frac{\psi(q)\varphi(q)}{q} < \infty, \\ 
		1 &\text{ if } \sum_{q \in \mathbb{N}} \frac{\psi(q)\varphi(q)}{q} = \infty,\end{cases}\end{equation}
        where $\varphi$ denotes the Euler totient function.
        
	Ram\'{i}rez \cite{R17} extended the Duffin--Schaeffer counterexamples to the inhomogeneous setup, showing that for \textit{every} fixed $\gamma \in \mathbb{R}$, there exists a (non-monotonic) $\psi: \mathbb{N} \to [0,1/2)$ that violates \eqref{khintchine}. Motivated by the homogeneous statement \eqref{eq:IDSC} (at the time still a conjecture), he conjectured that \eqref{eq:IDSC} holds for arbitrary $\gamma \in \mathbb{R}$, which he called the ``Inhomogeneous Duffin--Schaeffer Conjecture''. Since then, the conjecture and related questions concerning non-monotonic inhomogeneous approximation have been studied in several works, see e.g. \cite{ahr,BHV24, CT24, HMP, HR24, HL, OAI, Yu} and the references therein.\\

    Maynard, Pollington, and the author \cite{HMP} and, independently, He and Liao \cite{HL} proved that the inhomogeneous Duffin--Schaeffer Conjecture fails for certain parameters $\gamma$. More precisely, the conjecture was shown to be false for every non-zero rational $\gamma$, which in \cite{HMP} was extended to irrationals that are exceptionally well-approximable by rationals.
Quoting from \cite{HMP},\\

\begin{quote}
    \textit{``[I]t is clear that our approach is restricted to exceptionally well-approximable $\gamma$. The behaviour for arbitrary, in particular non-Liouville $\gamma$, remains widely open. It is not clear whether the Diophantine properties of the shift play a decisive role.''}
\end{quote}\vspace{5mm}

    In this article, we show that a different form of counterexample allows us to dispense with any Diophantine assumption whatsoever, providing a full negative  answer to the Inhomogeneous Duffin--Schaeffer Conjecture.
	
	\begin{thm}\label{thm_counter}
    For every real $\gamma \neq 0$,
	 there exists $\psi: \mathbb{N} \to [0,1/2)$ with 
		\[\sum_{q \in \mathbb{N}} \frac{\psi(q)\varphi(q)}{q} = \infty, \quad \text{ while } \quad \lambda(W'(\psi,\gamma)) = 0.\]
	\end{thm}
\begin{rem*}
    We remark that our argument can be adapted to provide a more general transference principle.
The existence of a counterexample for a \textit{single} inhomogeneous parameter $\gamma_0\in\mathbb R$ implies, in a constructive way, the existence of such a counterexample for \textbf{every irrational} $\gamma$.
Applying this result to 
$\gamma_0 = 1$, combined with the rational counterexamples obtained in \cite{HMP} or \cite{HL}, immediately provides the conclusion of Theorem \ref{thm_counter}. For presentational purposes, we have instead opted to provide a particularly clean direct proof to see the interplay between small and large prime factors appearing in the construction of the counterexample.
\end{rem*}
    
We remark that OpenAI \cite{OAI} recently announced a proof of the so-called \textit{weak inhomogeneous Duffin--Schaeffer Conjecture}, valid for every $\gamma \in \mathbb{R}$: for any $\psi: \mathbb{N} \to [0,\infty)$, we have 
\begin{equation}\label{eq:WIDSC}
    \sum_{q \in \mathbb{N}} \frac{\varphi(q)\psi(q)}{q} = \infty \implies \lambda(W(\psi,\gamma)) = 1.
\end{equation}
Note that \eqref{eq:WIDSC} can be viewed as an ``extra-divergence'' statement: the definition of $W(\psi,\gamma)$, in contrast to $W'(\psi,\gamma)$, comes with no coprimality assumption, so the arising sum of measures equals $\sum_{q \in \mathbb{N}} 2\psi(q)$, as in Khintchine's Theorem \eqref{khintchine}. The implication 
\begin{equation*}
    \sum_{q \in \mathbb{N}} \psi(q) = \infty \implies \lambda(W(\psi,\gamma)) = 1
\end{equation*}
was, however, ruled out by Ram\'{i}rez \cite{R17}.
Note that in the case of $\gamma = 0$, the Koukoulopoulos--Maynard Theorem proves that \eqref{eq:WIDSC} follows from
\begin{equation}\label{eq:KM}
    \sum_{q \in \mathbb{N}} \frac{\varphi(q)\psi(q)}{q} = \infty \implies \lambda(W'(\psi,\gamma)) = 1,
\end{equation}
and the trivial inclusion $W'(\psi,\gamma) \subseteq W(\psi,\gamma)$.
Theorem \ref{thm_counter} rules out that \eqref{eq:KM} holds for \textit{any} $\gamma \neq 0$. However, adapting the coprimality condition to rational $\gamma = \frac{A}{B}$, sometimes referred to as ``shift-reduction'' (see e.g. \cite{ahr,BHV24,CT24}), allows one to deduce \eqref{eq:WIDSC} from the implication
\begin{equation}
    \sum_{q \in \mathbb{N}} \frac{\varphi(q)\psi(q)}{q} = \infty \implies \lambda(W_s'(\psi,\tfrac{A}{B})) = 1,
\end{equation}
where

\[W_s'\left(\psi,\tfrac{A}{B}\right) := \left\{\alpha \in [0,1): \left\lvert \alpha - \frac{a + \frac{A}{B}}{q}\right\rvert \leq \frac{\psi(q)}{q} \quad \text{for i.m. } (a,q) \in \mathbb{Z} \times \mathbb{N}, \gcd(aB + A,q) = 1 \right\},\]
see \cite{BHV24}. A natural strategy for irrational $\gamma$ would be to replace $\gamma$ with good rational approximations (with the quality of approximation necessary depending on $q$ and $\psi(q)$), and adapt the coprimality conditions accordingly. In some sense, the proof of OpenAI \cite{OAI} does something like this for small primes, while they make use of the extra-divergence in \eqref{eq:WIDSC} for large primes in a different way.\footnote{The currently available AI-generated proof deviates very much from the standard language in this area. A cleaner proof exposition that is more closely aligned with previously developed techniques and terminology is currently a work in progress.} 

As will become apparent in Section \ref{sec:heuristic}, our construction uses the ``large primes'' to reduce the problem for the ``small primes'' to the case of $\gamma = 1$. In this case, the classical coprimality condition $\gcd(a,q)=1$ fails to yield the desired conclusion, as witnessed by the counterexamples of \cite{HMP} or \cite{HL}. However, for $\gamma = 1$, the shift-reduction  $\gcd(a+1,q)=1$ works out by an immediate application of the (homogeneous) Koukoulopoulos--Maynard Theorem. This illustrates the importance of adapting the coprimality condition depending on the inhomogeneous parameter.
	
	\subsection*{Acknowledgments}
	MHT was funded by the Austrian Science Fund (FWF) project\\ 10.55776/ESP5134624. He thanks Andy Pollington for numerous discussions which contributed substantially to the ideas presented in this article.

     \subsection*{AI contribution, declaration of usage, and things learned from the AI proof}
The author worked through the AI-generated proof of the weak Inhomogeneous Duffin--Schaeffer Conjecture \cite{OAI}, which he did in conversation with AI (Chat-GPT Astra 6.2). In that proof, a crucial aspect is separating primes into ``small, medium, and large primes''. Roughly speaking, and as mentioned above, small primes go through a ``shift-reduction procedure'', while large primes are tested against their residues $\lfloor p \gamma \rceil \mod \Pi$, where $\Pi$ is the product of the smaller primes processed before. The potential of $\lfloor p \gamma \rceil \mod \Pi$ lying in a fixed residue class for all large primes  was discussed with AI (Chat-GPT Astra 6.2), in the context of understanding the proof of \cite{OAI}.
Questioning the necessity of the maneuvers in the proof of \cite{OAI}, the author  then found the counterexample provided above, without further AI assistance.
In summary, the statements established in this article, as well as the manuscript, was produced solely by the author, apart from a final typo-fixing provided by AI.

   \subsection*{Notation}
We use the Vinogradov notations $\ll,\gg$. We write $\{x\}$ for the fractional part of $x$, $\lVert x \rVert$ for the distance to the nearest integer, and $\lfloor x \rceil$ for the nearest integer to $x$, with $\lfloor \tfrac{1}{2} \rceil := 1$. Sums and products over $p$ are understood to run over prime numbers.
    
\section{Heuristic overview of the proof}\label{sec:heuristic}

In this section, we elaborate on the ideas of the proof, review earlier work, and explain how the new construction relates to those earlier approaches.

We first recall the original homogeneous counterexample of Duffin--Schaeffer \cite{DS41}. Consider a large product of primes 
$\Pi := \Pi(x) := \prod_{p \leq x} p$, and define $\psi$ blockwise as (putting some technicalities aside)

\begin{align*}
\psi_x(q) &:= \begin{cases}
     \frac{\varepsilon q}{2 \Pi} &\text{ if } q \mid \Pi,\\
    0 &\text{ otherwise,}
\end{cases}
\end{align*}
for some $\varepsilon = \varepsilon_x > 0$ specified later.
Later, one takes $\psi = \sum_{x} \psi_x$, where $x$ runs through a very sparse set of integers, ensuring that $\sum_{x}\varepsilon_x < \infty$. This then concludes the proof of the counterexample by an application of the first Borel--Cantelli Lemma. From now on, all considerations are done on a fixed block of integers determined by $x$. Hence we suppress here, and in all of the further discussion, the parameter $x$ from the finitely supported functions $\psi_x$. By the weights chosen above, $\frac{\psi(q)}{q} = \frac{\varepsilon}{2 \Pi}$ for all $q \in \supp \psi$. Crucially, the approximation sets
\[A_q := \{\alpha \in [0,1): \lVert q \alpha \rVert \leq \psi(q)\}\]
form a union of intervals of length $\frac{\varepsilon}{\Pi}$ around fractions $\frac{a}{q}, a \in \mathbb{Z}$. Since $\frac{a}{q} = \frac{a \Pi/q}{\Pi}$ is also a fraction with denominator $\Pi$, we have that $A_q \subseteq A_{\Pi}$ for all $q \in \supp \psi$, and hence
\[\lambda\left(\bigcup_{q \in \supp \psi} A_q\right) = \lambda\left(A_{\Pi}\right)
= \varepsilon,
\]
while
\[\sum_{q \in \supp \psi} \lambda(A_q) = \varepsilon \sum_{q \mid \Pi} \frac{q}{\Pi} = \varepsilon \prod_{p \leq x} \left(1 + \frac{1}{p}\right)
\approx \varepsilon \log x.
\]
By normalizing $\varepsilon = \frac{1}{\log x}$,
we obtain
\[\sum_{q \in \supp \psi} \lambda(A_q) \approx 1, \quad \lambda\left(\bigcup_{q \in \supp \psi} A_q\right) \ll \frac{1}{\log x}.\]
By blockwise definition and choosing $x$ sparse enough such that $\sum_{x}\frac{1}{\log x} < \infty$, the discrepancy between the sum of measures and the measure of the union is enough to make the counterexample work.

The first ingredient of the inhomogeneous construction of Ram\'{i}rez \cite{R17}, slightly adapted here for illustrative purposes\footnote{The construction presented here is closer to that of Hesseling--Ram\'{i}rez \cite[Proposition 2.1]{HR26}, but is still very much in the spirit of the original construction in \cite{R17}.}, is to observe that it suffices to only consider divisors $q = \frac{\Pi}{p}$ to be in the support, since  
\[\sum_{q \in \supp \psi} \lambda(A_q) = \varepsilon \sum_{p \mid \Pi} \frac{1}{p} \approx \varepsilon \log \log x\]
still contributes an unbounded factor $\log \log x$ that can be exploited similarly to the above. However, to ensure that the inhomogeneous intervals

\[A_q(\gamma) := \{\alpha \in [0,1): \lVert q \alpha - \gamma\rVert \leq \psi(q)\}\]
lie almost ``on top of each other'', the second ingredient is as follows: we additionally impose the condition 
$\lVert p \gamma -  c\rVert < \varepsilon/2$
for a fixed $c \in [0,1)$ for all $p$ used in the construction of $\Pi$.\footnote{In the original construction, $c = \gamma$; this is not necessary to force the conclusion presented, see again \cite{HR26}.} That condition still allows us to find (for the particularly challenging case of $\gamma$ being irrational) sufficiently many primes such that 
\[\sum_{p: \lVert p \gamma -  c\rVert < \varepsilon/2} \frac{1}{p} = \infty,\]
made possible by Vinogradov's equidistribution result \cite{Vin54} for $(p\gamma)_{p \in \mathbb{P}} \pmod 1$.
Consequently, one can extract a large but finite set $\mathcal{P}$ with 
$\lVert p \gamma - c\rVert < \varepsilon/2, p \in \mathcal{P}$, such that $\sum_{p \in \mathcal{P}}\frac{1}{p}$ can be chosen arbitrarily large.
Setting $\Pi = \prod_{p \in \mathcal{P}}p$, the shifted fractions for $q = \frac{\Pi}{p}$ satisfy

\[\frac{a + \gamma}{q} = \frac{pa + p\gamma}{\Pi}
= \frac{pa + \lfloor p\gamma -c\rceil + c + \delta}{\Pi}, \quad \lvert \delta \rvert \leq \varepsilon/2.
\]
Therefore, all shifted fractions are close to
$\frac{\mathbb{Z} + c}{\Pi}$, and this holds for \textit{all} $p \in \mathcal{P}$ simultaneously.
Consequently, 
\[\bigcup_{q \in \supp \psi} A_q(\gamma)
\subseteq \{\alpha \in [0,1): \lVert \Pi\alpha - c \rVert \leq \varepsilon\},\]
hence $\lambda\left(\bigcup_{q \in \supp \psi} A_q(\gamma)\right) \leq 2 \varepsilon$, whereas
\[\sum_{q \in \supp \psi}\lambda(A_q(\gamma)) = \varepsilon \sum_{p \mid \Pi}\frac{1}{p}\]
can be chosen arbitrarily large, and the proof concludes as before.

Let us now turn our attention to the coprime variant $W'(\psi,\gamma)$. Clearly, the homogeneous Duffin--Schaeffer-type counterexample does not generalize to coprime fractions, since the equality $\frac{a}{q} = \frac{a \Pi/q}{\Pi}$ is no longer a problem, as
$\frac{a \Pi/q}{\Pi}$ is not a reduced fraction. This somewhat trivial observation led to the Duffin--Schaeffer Conjecture, which was eventually proven in a breakthrough result by Koukoulopoulos--Maynard \cite{KM}. In the case of $\gamma \neq 0$, this clear disjointness is no longer available: to see this in a particularly clean setup, let $\gamma = 1$. Then
$\frac{a}{q} = \frac{a \Pi/q}{\Pi}$ is not ruled out by the conditions
\[\gcd(a-1,q) = 1, \quad \gcd(a\tfrac{\Pi}{q} - 1,\Pi) = 1.\] For $\gamma = 1$ (respectively  exceptionally well-approximable $\gamma$), the potential centers nevertheless lie on (respectively very close to) the grid
$\frac{\mathbb{Z}}{\Pi}$ (respectively $\frac{\mathbb{Z}}{s \Pi}$ for $\gamma \approx r/s$). This fact alone, however, does not yield a counterexample:
defining the coprime approximation sets
\[A_q'(\gamma) := \{\alpha \in [0,1): \exists a \in \mathbb{Z}, \gcd(a,q) = 1,  \lvert q \alpha -a - \gamma\rvert \leq \psi(q)\},\]
we get
\[\sum_{q \in \supp{\psi}}\lambda(A_q'(\gamma))
= \frac{\varepsilon}{\Pi} \sum_{q \mid \Pi} \varphi(q) = \varepsilon,
\]
and the approximations by fractions in $\frac{\mathbb{Z}}{\Pi}$ yield the same measure $\varepsilon$. Hence a further saving has to arise from the shifted coprimality condition. This saving arises from the observation that while the on \textit{average} over all
$a \in \mathbb{Z}_{\Pi}$ one has exactly one representation as 
\[a = \frac{\Pi}{q}b, \quad \gcd(b-1,q) = 1, q \mid \Pi,\]
as witnessed by $\sum_{q \mid \Pi} \varphi(q) = \Pi$, a \textit{typical} $a$ has \textit{no} such representation. This follows from the fact that very few $a$ (those where $\gcd(a,\Pi)$ has unusually many prime divisors) have many such representations, which leaves no representations for most of the remaining $a$ with a generically small number of prime divisors. The effect can be compared with the discrepancy between the \textit{average} number of divisors of integers of size $x$ being roughly $\log{x}$, whereas a \textit{typical} integer $x$ has only roughly $(\log{x})^{\log{2}}$ divisors, as illustrated, for instance, by the theorems of Hardy--Ramanujan \cite{HR17} or Erd\H{o}s--Kac \cite{EK40}. A careful examination of this leads to a gain of $e^{c \sum_{p \mid \Pi} \frac{1}{p}}$, which can be made arbitrarily large.
For a more detailed explanation of this counterexample and the underlying phenomenon, we refer the reader to the heuristic provided in \cite{HMP}.\\

For $\gamma$ that is not too well approximable, it is less clear how to recover such a grid structure $\frac{\mathbb{Z} + c}{\Pi}$ for all divisors of $\Pi$.
Indeed, imposing restrictions $\lVert p \gamma -c\rVert \leq \varepsilon/2$ as in the Ram\'{i}rez-type construction ensures that for $q = \frac{\Pi}{p}$, the shifted approximations $\frac{a + \gamma}{q}$ are close to $\frac{\mathbb{Z}+c}{\Pi}$. However, already for $q = \frac{\Pi}{p_1p_2}$, we have
\[\frac{a + \gamma}{q}  = \frac{b + \{p_1p_2\gamma\}}{\Pi},\]
and individual control over $\{p_1\gamma\}, \{p_2\gamma\}$ gives little control over $\{p_1p_2\gamma\}$, let alone on arbitrary $\{d\gamma\}, d \mid \Pi$. A potential equidistribution phenomenon for $(d\gamma)_{d \mid \Pi} \pmod 1$, in a correspondingly weighted sense, regardless of the choice of prime factors for $\Pi$, left open the possibility of the inhomogeneous Duffin--Schaeffer Conjecture being true for $\gamma$ that is not too well approximable.
Clearly, a strategy to rule this out would be to choose, as in the Ram\'{i}rez-type example, the support only on $q = \frac{\Pi}{p}$, which can be forced to concentrate close to the grid
$\frac{\mathbb{Z}+c}{\Pi}$. However, due to the Euler totient factor, the sum of measures here equals
\begin{equation}\label{exponential_loss}
\sum_{q \in \supp \psi}\lambda(A_q'(\gamma))
\approx \varepsilon \prod_{p \mid \Pi}\left(1 - \frac{1}{p}\right) \cdot \sum_{p \mid \Pi} \frac{1}{p} \approx \varepsilon \exp\left(-\sum_{p \mid \Pi} \frac{1}{p}\right)\sum_{p \mid \Pi} \frac{1}{p}.
\end{equation}
Thus the unbounded factor $\sum_{p \mid \Pi} \frac{1}{p}$ exploited in the Ram\'{i}rez approach is outweighed in an exponential way by the restriction of the support, hence the corresponding sum of measures is $\ll \varepsilon$. In particular, the construction no longer yields a divergent sum, and is therefore no candidate for a counterexample.

The idea in the current manuscript is to combine the approaches described above in a suitable way: we start with the approach of \cite{HMP} for the case of $\gamma = 1$, i.e., we define a product of many prime factors $\Pi_s$. Note that here, for $q_0 \mid \Pi_s$,
we get no control whatsoever over the shifts 
$c_{q_0} := \left\{\frac{\Pi_s}{q_0}\gamma\right\}$ appearing in
\[\frac{a + \gamma}{q_0} \in \frac{\mathbb{Z} + c_{q_0}}{\Pi_s},\]
but choose $\Pi_s$ in such a way that $\sum_{p \mid \Pi_s}\frac{1}{p}$ is large. We then build on top of this another product of (much) larger primes
$\Pi_{\ell}$, for which we want to make the Ram\'{i}rez-type argument work: we impose the condition that $\lVert p \gamma\rVert$ is very small for $p \mid \Pi_{\ell}$, and take 
\[\supp \psi = \left\{q = q_0\frac{\Pi_{\ell}}{p}: p \mid \Pi_{\ell}, q_0 \mid \Pi_s\right\},\] that is, we take all divisors of $\Pi_s$, but only divisors of $\Pi_{\ell}$ that miss exactly one prime.
In this way, fixing $q_0 \mid \Pi_s$ for now, we have for each $p \mid \Pi_{\ell}$ that
\[\frac{a + \gamma}{q_0 \frac{\Pi_{\ell}}{p}} = \frac{pa + p\gamma}{q_0 \Pi_{\ell}}, 
\]
which, by our assumption on $\lVert p\gamma\rVert$, is very close to the grid
$\frac{\mathbb{Z}}{q_0 \Pi_{\ell}}$. 

However, the coprimality condition on $a$ might still behave somewhat chaotically on $pa + \lfloor p \gamma\rceil$ when $p$ runs through $\mathcal{P}$. Therefore, we additionally impose for every prime $p \mid \Pi_{\ell}$ the condition 
\[\lfloor p \gamma\rceil \equiv 1 \pmod{\Pi_s},\] which clearly implies
$\lfloor p \gamma\rceil \equiv 1 \pmod{q_0}$ for all $q_0 \mid \Pi_s$. These two assumptions on $p$ are compatible, as 
\[\left\lVert p \frac{\gamma}{\Pi_s} - \frac{1}{\Pi_s}\right\rVert \leq \frac{1}{\Pi_s^3}\]
ensures both. Note that at this point of the construction, $\Pi_s$ is already fixed, hence we may apply Vinogradov's equidistribution theorem \cite{Vin54} for $(p (\gamma/\Pi_s))_{p \in \mathbb{P}} \pmod 1$.
In this way, we get that $\frac{a + \gamma}{q_0 \frac{\Pi_{\ell}}{p}}, \gcd(a,q) = 1$ is very close to some $\frac{b + 1}{q_0 \Pi_{\ell}}$, with $\gcd(b,q_0) = 1$.
Letting $q_0$ run through all divisors of $\Pi_s$, one obtains containment in the 
 counterexample block of \cite{HMP} for $\gamma = 1$, apart from the whole system being multiplied by $\Pi_{\ell}$. Applying the preimage of the measure-preserving map 
$T_{\Pi_{\ell}}: \alpha \mapsto \Pi_{\ell}\alpha \pmod 1$, one can recycle the Hardy--Ramanujan-type phenomenon exploited in \cite{HMP}.

However, for a fixed $p \mid \Pi_{\ell}$, the
loss in the sum of measures by this containment is $\approx \frac{1}{p}$, as only 
fractions with numerator $pa + \lfloor p \gamma\rceil$ are considered.
By the standing assumption of $\frac{\psi(q)}{q}$ being constant on its support, one needs to choose
 $\frac{\psi(q)}{q} \approx \frac{1}{\Pi_{s}\Pi_{\ell}}$, as $T_{\Pi_{\ell}}$ transforms this to an approximation radius $\frac{1}{\Pi_{s}}$ on the normalized $\gamma = 1$ setup, as necessary for \cite{HMP}. 
Consequently, the mass constructed for a single large prime amounts only to

\[\frac{1}{\Pi_s \Pi_{\ell}}\sum_{q_0 \mid \Pi_s} \varphi(q_0 \Pi_{\ell}/p)
= \frac{1}{p}\left(1 - \frac{1}{p}\right)^{-1} \prod_{p' \mid \Pi_{\ell}}\left(1 - \frac{1}{p'}\right) \approx \frac{1}{p}\prod_{p' \mid \Pi_{\ell}}\left(1 - \frac{1}{p'}\right).
\]
Since $p$ is arbitrarily large, this does not allow us to gather constant mass on the block. However, choosing $\Pi_{\ell}$ such that 
$\sum_{p \mid \Pi_{\ell}} \frac{1}{p} \approx 1$, we obtain a total mass of 
\[\frac{1}{\Pi_s \Pi_{\ell}}\sum_{p \mid \Pi_{\ell}}\sum_{q_0 \mid \Pi_s} \varphi(q_0 \Pi_{\ell}/p)
 \approx \sum_{p \mid \Pi_{\ell}}\frac{1}{p}\prod_{p' \mid \Pi_{\ell}}\left(1 - \frac{1}{p'}\right) \approx 1 \cdot e^{-1},
\]
which is bounded away from zero. In summary, the exponential loss of 
\eqref{exponential_loss} becomes affordable, as $\sum_{p \mid \Pi_{\ell}} \frac{1}{p}$ is bounded, with the saving coming from $\sum_{p \mid \Pi_{s}} \frac{1}{p}$:
more generally, writing $\Sigma_{s} := \sum_{p \mid \Pi_s} \frac{1}{p}, \Sigma_{\ell} := \sum_{p \mid \Pi_{\ell}} \frac{1}{p}$, we have achieved
\[\sum_{q \in \supp \psi} \frac{\varphi(q)\psi(q)}{q} \approx \Sigma_{\ell}e^{-\Sigma_{\ell}},\]
while from \cite{HMP}, we get
\[\lambda\left(\bigcup_{q \in \supp \psi} A_q'(\psi,\gamma)\right) \ll e^{-c \Sigma_s}.\]
The choice of $\Sigma_{\ell} \approx 1, \Sigma_{s} \to \infty$ now provides the desired result.

\section{Preliminaries}

 We use a standard procedure (via a Borel--Cantelli argument) from which Theorem \ref{thm_counter} then follows immediately, see \cite[Lemma 3.1]{HMP}.

\begin{lem}\label{obv_key_lem}
Let $\gamma \neq 0$ be fixed.
Then for every $\varepsilon > 0$ and all $X$ sufficiently large, there exist $Y>X$ and $\psi_X: \mathbb{N} \to [0,1/2)$ with support in $[X,Y]$ such that 
\[\sum_{q \in [X,Y]} \frac{\psi_X(q)\varphi(q)}{q} \geq \frac{1}{100},\]
but 
\[\lambda\left(\bigcup_{q \in [X,Y]}A_q'(\psi_X,\gamma)\right) \ll \varepsilon,\]
with an implied absolute constant.
\end{lem}

It remains to provide a proof of Lemma \ref{obv_key_lem}.
We make use of the following result of \cite{HMP}.

\begin{lem}[\cite{HMP}, Proof of Lemma 3.1 for $\gamma = 1$]\label{lem_gamma_1}
We fix consecutive primes $X < p_1<\dots <p_k$ and set 
\[
\Pi_s := \Pi_s(X,k) := \prod_{i = 1}^k p_i\qquad \text{and}\qquad\Sigma_s := \Sigma_s(X,k) := \sum_{i = 1}^k \frac{1}{p_i}.
\]
We then define
\begin{align*}
\widehat{\psi}_X(q) := \widehat{\psi}_{X,k}(q) &:= \begin{cases}
     \frac{q}{2\Pi_s} &\text{ if } q \mid \Pi_s, \,q > 1,\\
    0 &\text{ otherwise,}
\end{cases}\\
Y &:= \Pi_s.\end{align*}
Then
\[\sum_{q \in [X,Y]} \frac{\widehat{\psi}_X(q)\varphi(q)}{q} 
\geq \frac{1}{3},
\]
while
\[\lambda\left(\bigcup_q A_q'(\widehat{\psi}_X,1)\right) \ll \exp(-10^{-6} \Sigma_s(X,k)).\]
\end{lem}

\section{The proof of Theorem \ref{thm_counter}}

Since counterexamples for every $\gamma \in \mathbb{Q} \setminus \{0\}$ were constructed in \cite{HMP,HL}, we will from now on assume that $\gamma$ is irrational.
Let $\varepsilon> 0$, and $X$ sufficiently large. We now choose $k$ sufficiently large that, in the notation of Lemma \ref{lem_gamma_1},
$\varepsilon > \exp(-10^{-6} \Sigma_s(X,k))$.
Next, we define $\Pi_{\ell} := \prod_{p \in \mathcal{P}} p$ such that:

\begin{enumerate}
    \item[(i)] $\mathcal{P} \subseteq \mathbb{P} \cap (p_{k},\infty)$.
    \item[(ii)] $\Sigma_{\ell} := \sum_{p \in \mathcal{P}} \frac{1}{p} \in [1,2]$.
    \item[(iii)] For all $p \in \mathcal{P}$, \[\lVert p \gamma \rVert \leq \frac{1}{\Pi_s^2}.\]
    \item[(iv)] For all $p \in \mathcal{P}$, \[\left\lVert p \frac{\gamma}{\Pi_s} - \frac{1}{\Pi_s}\right\rVert \leq \frac{1}{\Pi_s^3}.\]
\end{enumerate}

We claim that for every irrational $\gamma$, we may find such a set $\mathcal{P}$ satisfying (i) -- (iv): indeed, by Vinogradov's classical result \cite{Vin54}, $(p (\gamma/\Pi_s))_{p \in \mathbb{P}} \mod 1$ is equidistributed, hence by summation by parts,
\[\sum_{\substack{p \in \mathbb{P}\\ p \frac{\gamma}{\Pi_s} \in \left[\frac{1}{\Pi_s} - \frac{1}{\Pi_s^3}, \frac{1}{\Pi_s} + \frac{1}{\Pi_s^3}\right] \pmod 1 }} \frac{1}{p} = \infty.\]
We remark here that $\Pi_s$ is fixed, hence this is a long interval, and (non-quantitative) equidistribution suffices. Hence clearly, (i), (ii) and (iv) can be satisfied, and (iii) is implied by (iv).

For $p \in \mathcal{P}$, we now define 

\begin{align*}
\psi_{p}(q):= \psi_{p,X,k}(q) &:= \begin{cases}
     \frac{q}{4\Pi_s\Pi_{\ell}} &\text{ if } q = q_0 \cdot \frac{\Pi_{\ell}}{p}, q_0 \mid \Pi_s, q_0 > 1,\\
    0 &\text{ otherwise,}
\end{cases}\\
\end{align*}
and set
\[\mathcal{A}_p(\gamma) := \bigcup_{q \in \supp \psi_p}A_q'(\psi_p,\gamma).\]
We now make use of the following statement, proven later.
\begin{lem}\label{lem_measure_p}
In the above notation, we have the following two properties.
    \begin{itemize}
        \item[(a)] \begin{equation}\label{inclusion}
    \mathcal{A}_p(\gamma) \subseteq T_{\Pi_{\ell}}^{-1}\left(\bigcup_{q \in \mathbb{N}} A_q'(\widehat{\psi}_X,1)\right),
\end{equation}
where $T_n: [0,1) \to [0,1), \alpha \mapsto n\alpha \mod 1$ denotes the times $n$ map. 
\item[(b)]
\[\sum_{p \in \mathcal{P}}\sum_{q \in \mathbb{N}}\frac{\psi_p(q)\varphi(q)}{q} \geq \frac{1}{100}.\]
    \end{itemize}
\end{lem}
Assuming Lemma \ref{lem_measure_p} for the moment, note that the right-hand side of \eqref{inclusion} no longer depends on $p$, hence we can deduce
\[\bigcup_{p \in \mathcal{P}}\mathcal{A}_p(\gamma) 
\subseteq T_{\Pi_{\ell}}^{-1}\left(\bigcup_{q \in \mathbb{N}} A_q'(\widehat{\psi}_X,1)\right).
\]
By Lemma \ref{lem_gamma_1}, we have 
\[\lambda\left(\bigcup_{q \in \mathbb{N}} A_q'(\widehat{\psi}_X,1)\right)\ll \varepsilon,\]
and since $T_n$ is measure-preserving, the same bound applies to 
$\bigcup_{p \in \mathcal{P}}\mathcal{A}_p(\gamma)$.
Hence setting $\psi_X = \sum_{p \in \mathcal{P}}\psi_p$ (note that the supports of $ (\psi_p)_{p \mid \Pi_{\ell}}$ are pairwise disjoint), we get

\[\lambda\left(\bigcup_{q \in \mathbb{N}} A_q'({\psi}_X,\gamma)\right)
\leq \lambda\left(\bigcup_{q \in \mathbb{N}} A_q'(\widehat{\psi}_X,1)\right) \ll \varepsilon.
\]
Setting $Y = \Pi_s\Pi_{\ell}$, the result of Lemma \ref{obv_key_lem}, and hence Theorem \ref{thm_counter}, follows immediately once Lemma \ref{lem_measure_p} has been  established.

\begin{proof}[Proof of Lemma \ref{lem_measure_p}]
    We start with the proof of (a). Assume that $\alpha \in [0,1)$ satisfies 
\[\left\lvert \alpha - \frac{a + \gamma}{q}\right\rvert \leq \frac{\psi_p(q)}{q} =  \frac{1}{4\Pi_{s}\Pi_{\ell}}, \quad \gcd(a,q) = 1,\]
where $q = \frac{q_0\Pi_{\ell}}{p}$ for some $q_0 \mid \Pi_s, q_0 > 1$. Then
\[\frac{a + \gamma}{q} = \frac{pa + \lfloor p\gamma\rceil + \delta}{q_0\Pi_{\ell}},\]
where $|\delta| < \frac{1}{\Pi_s^2}$, by (iii).
Furthermore, by (iv), we obtain 
\[\lfloor p\gamma\rceil \equiv 1  \mod \Pi_s.\]
Consequently, the integer 
$b := pa + \lfloor p \gamma\rceil - 1$ satisfies
$b \equiv pa \mod \Pi_s$, and since
$p \nmid \Pi_s,\gcd(a,q) = 1$, and $q_0 \mid q$, we deduce $\gcd(b,q_0) = 1$. Hence, there exists $b \in \mathbb{Z}$ such that
\[\left\lvert \alpha - \frac{b + 1 + \delta}{q_0\Pi_{\ell}}\right\rvert \leq \frac{1}{4\Pi_{s}\Pi_{\ell}}, \quad \gcd(b,q_0) = 1,\]
or equivalently,
\[\left\lvert \Pi_{\ell}\alpha - \frac{b + 1 + \delta}{q_0}\right\rvert \leq \frac{1}{4\Pi_{s}}, \quad \gcd(b,q_0) = 1,\]
which implies
\[\left\lvert \Pi_{\ell}\alpha - \frac{b + 1}{q_0}\right\rvert \leq \frac{1}{2\Pi_{s}} = \frac{\widehat{\psi}_X(q_0)}{q_0}, \quad \gcd(b,q_0) = 1.\]
Note that replacing $b$ by $b - \lfloor \Pi_{\ell}\alpha \rfloor q_0$ preserves the coprimality condition. Hence the above is equivalent to
\[\alpha \in T_{\Pi_\ell}^{-1}\left(A'_{q_0}(\widehat{\psi}_X,1)\right),\]
 and (a) follows.

To prove (b), note that writing $q = q_0 \frac{\Pi_{\ell}}{p}, q_0 > 1$, we have
\[\sum_{q \in \mathbb{N}}\frac{\varphi(q)\psi_p(q)}{q}
= \frac{1}{4 \Pi_s} \sum_{\substack{q_0 \mid \Pi_s\\q_0 \neq 1}} \varphi(q_0) \frac{\varphi(\Pi_{\ell}/p)}{\Pi_{\ell}}.
\]
By (ii), for $X$ sufficiently large, 
\[\frac{\varphi(\Pi_{\ell}/p)}{\Pi_{\ell}/p} \geq \prod_{p' \in \mathcal{P}} \left(1 - \frac{1}{p'}\right)
\geq \frac{1}{e^{2.01}} \geq \frac{1}{10},\]
hence
\[\frac{1}{4 \Pi_s} \sum_{\substack{q_0 \mid \Pi_s\\q_0 \neq 1}} \varphi(q_0) \frac{\varphi(\Pi_{\ell}/p)}{\Pi_{\ell}}
\geq \frac{1}{40p} \frac{1}{\Pi_s} \sum_{\substack{q_0 \mid \Pi_s\\q_0 \neq 1}}\varphi(q_0) \geq \frac{1}{50p}.
\]
Summing over $p \in \mathcal{P}$ and using (ii) once more proves (b).
\end{proof}

    \bibliographystyle{plain}

\bibliography{bibliography.bib}

@misc{HMP,
    author = {M. Hauke-Treuer and J. Maynard and A. Pollington},
    title = {Counterexamples to the inhomogeneous {Duffin--Schaeffer} conjecture},
    year = {2026},
    eprint = {2609.30921},
    archivePrefix = {arXiv},
    note = {preprint, arXiv:2609.30921},
    url = {https://arxiv.org/abs/2609.30921}
}

@misc{HR26,
    author = {S. M. Hesseling and F. A. Ram{\'i}rez},
    title = {{Duffin--Schaeffer} examples, real residue systems,
             and {Bohr}-set primes},
    year = {2026},
    eprint = {2602.23511},
    archivePrefix = {arXiv},
    primaryClass = {math.NT},
    note = {With an appendix by M. Hauke. Preprint, arXiv:2602.23511},
    url = {https://arxiv.org/abs/2602.23511}
}

@misc{OAI,
    author = {{OpenAI}},
    title = {The weak inhomogeneous {Duffin--Schaeffer} conjecture},
    year = {2026},
    note = {preprint, 25 September 2026, 
    \href{https://github.com/openai/math/blob/main/preprints/The-weak-inhomogeneous-Duffin-Schaeffer-conjecture-September-25-2026/paper.pdf}{available here}}
}

@misc{HL,
    author = {Y. He and L. Liao},
    title = {Counterexamples to the inhomogeneous {Duffin--Schaeffer} conjecture for a residual set of shifts},
    year = {2026},
    eprint = {2609.30870},
    archivePrefix = {arXiv},
    note = {preprint, arXiv:2609.30870},
    url = {https://arxiv.org/abs/2609.30870}
}

@article {KM,
    AUTHOR = {Koukoulopoulos, D. and Maynard, J.},
     TITLE = {On the {D}uffin-{S}chaeffer conjecture},
   JOURNAL = {Ann. of Math. (2)},
  FJOURNAL = {Annals of Mathematics. Second Series},
    VOLUME = {192},
      YEAR = {2020},
    NUMBER = {1},
    DOI = {10.4007/annals.2020.192.1.5},
     PAGES = {251--307},
}

@article{HR24,
    author = {M. Hauke-Treuer and F.~A. Ram{\'i}rez},
    title = {The {Duffin--Schaeffer} conjecture with a moving target},
    journal = {Discrete Anal.},
    year = {2026},
    note = {Paper No.~8, 31 pp.},
    doi = {10.19086/da.177623},
    url = {https://doi.org/10.19086/da.177623}
}

@article {Yu,
    AUTHOR = {Yu, H.},
     TITLE = {On the metric theory of inhomogeneous {D}iophantine
              approximation: an {E}rd{\H{o}}s-{V}aaler type result},
   JOURNAL = {J. Number Theory},
FJOURNAL = {Journal of Number Theory},
    VOLUME = {224},
      YEAR = {2021},
     PAGES = {243--273},
  doi = {10.1016/j.jnt.2021.01.012},
}

@article {CT24,
    AUTHOR = {Chow, S. and Technau, N.},
     TITLE = {Littlewood and {D}uffin-{S}chaeffer-type problems in
              {D}iophantine approximation},
   JOURNAL = {Mem. Amer. Math. Soc.},
  FJOURNAL = {Memoirs of the American Mathematical Society},
    VOLUME = {296},
      YEAR = {2024},
    NUMBER = {1475},
     PAGES = {v+74},
      ISSN = {0065-9266,1947-6221},
      ISBN = {978-1-4704-6879-8; 978-1-4704-7812-4},
   MRCLASS = {11J83 (11H06 11J54 11J70 52C07)},
  MRNUMBER = {4744794},
       DOI = {10.1090/memo/1475},
       URL = {https://doi.org/10.1090/memo/1475},
}

@article {DS41,
    AUTHOR = {Duffin, R.~J. and Schaeffer, A.~C.},
     TITLE = {Khintchine's problem in metric {D}iophantine approximation},
   JOURNAL = {Duke Math. J.},
FJOURNAL = {Duke Mathematical Journal},
    VOLUME = {8},
      YEAR = {1941},
     PAGES = {243--255},
  doi = {10.1215/S0012-7094-41-00818-9},
}

@misc{BHV24,
    author = {V. Beresnevich and M. Hauke and S. Velani},
    title = {{Borel--Cantelli}, zero-one laws and
             inhomogeneous {Duffin--Schaeffer}},
    year = {2024},
    eprint = {2406.19198},
    archivePrefix = {arXiv},
    primaryClass = {math.NT},
    note = {Preprint, arXiv:2406.19198},
    url = {https://arxiv.org/abs/2406.19198}
}

@article{R17,
author = {{Ram{\'{i}}rez}, F.~A.},
title = {Counterexamples, covering systems, and zero-one laws for inhomogeneous approximation},
journal = {Int. J. Number Theory},
volume = {13},
number = {3},
pages = {633--654},
year = {2017},
doi = {10.1142/S1793042117500324},
URL = {http://www.worldscientific.com/doi/abs/10.1142/S1793042117500324},
eprint = {http://www.worldscientific.com/doi/pdf/10.1142/S1793042117500324}
}

@article {S64,
    AUTHOR = {Schmidt, W.~M.},
     TITLE = {Metrical theorems on fractional parts of sequences},
   JOURNAL = {Trans. Amer. Math. Soc.},
  FJOURNAL = {Transactions of the American Mathematical Society},
    VOLUME = {110},
      YEAR = {1964},
     PAGES = {493--518},
ISSN = {0002-9947,1088-6850},
    NUMBER = {3},
   MRCLASS = {10.33 (10.30)},
  MRNUMBER = {159802},
MRREVIEWER = {H.\ Kesten},
       DOI = {10.2307/1993695},
       URL = {https://doi.org/10.2307/1993695},
}

@article {szusz,
    AUTHOR = {Sz{\"u}sz, P.},
     TITLE = {\"{U}ber die metrische {T}heorie der {D}iophantischen
              {A}pproximation},
   JOURNAL = {Acta Math. Acad. Sci. Hungar.},
VOLUME = {9},
      YEAR = {1958},
     PAGES = {177--193},
  doi = {10.1007/bf02023871},
}

@article{HR17,
    author = {G.~H. Hardy and S. Ramanujan},
    title = {The normal number of prime factors of a number $n$},
    journal = {Quart. J. Math.},
    volume = {48},
    year = {1917},
    pages = {76--92}
}

@article{EK40,
    author = {P. Erd{\H{o}}s and M. Kac},
    title = {The {Gaussian} law of errors in the theory of
             additive number theoretic functions},
    journal = {Amer. J. Math.},
    volume = {62},
    year = {1940},
    pages = {738--742},
    doi = {10.2307/2371483}
}

@book{Vin54,
    author = {I.~M. Vinogradov},
    title = {The Method of Trigonometrical Sums in the Theory of Numbers},
    publisher = {Interscience Publishers},
    address = {London and New York},
    year = {1954},
    note = {Translated from the Russian, revised and annotated
            by K.~F. Roth and A. Davenport}
}

@misc{ahr,
    author = {D. Allen and M. Hauke-Treuer and F.~A. Ram{\'i}rez},
    title = {The inhomogeneous {Khintchine} {Theorem} in dimension two},
    year = {2026},
    eprint = {2605.19582},
    archivePrefix = {arXiv},
    primaryClass = {math.NT},
    note = {Preprint, arXiv:2605.19582},
    url = {https://arxiv.org/abs/2605.19582}
}

@article {K24,
    AUTHOR = {Khintchine, A.},
     TITLE = {Einige {S}\"atze \"uber {K}ettenbr\"uche, mit {A}nwendungen
              auf die {T}heorie der {D}iophantischen {A}pproximationen},
   JOURNAL = {Math. Ann.},
  FJOURNAL = {Mathematische Annalen},
    VOLUME = {92},
 YEAR = {1924},
    NUMBER = {1-2},
     PAGES = {115--125},
  doi = {10.1007/BF01448437},
}
\Addresses

\end{document}